\documentclass[mathpazo]{ataArxiv}

\usepackage{tikz}
\usetikzlibrary{positioning, arrows.meta}

\newcommand\Input{\mathcal{I}}
\newcommand\Output{\mathcal{O}}
\newcommand\Data{\mathcal{D}}
\newcommand\Funset{\mathfrak{F}}
\newcommand\Aset{\mathcal{A}}
\newcommand\Sset{\mathcal{S}}
\newcommand\Nueral{\mathcal{U}}
\newcommand\Ball{B}
\newcommand\Test{\mathcal{E}}
\newcommand\loss{\mathbb{L}}
\newcommand\risk{R}
\newcommand\Measure{\mathcal{M}}
\newcommand\regfun{\Phi}
\newcommand\vxi{\boldsymbol{\xi}}
\newcommand\vy{\boldsymbol{y}}
\newcommand\vs{\boldsymbol{s}}
\newcommand\vt{\boldsymbol{t}}
\newcommand\vz{\boldsymbol{z}}
\newcommand\vv{\boldsymbol{v}}
\newcommand\vu{\boldsymbol{u}}
\newcommand\vc{\boldsymbol{c}}
\newcommand\vsigma{\boldsymbol{\sigma}}
\newcommand\vpsi{\boldsymbol{\psi}}
\newcommand\vomega{\boldsymbol{\omega}}
\newcommand\vzeta{\boldsymbol{\zeta}}
\newcommand\vW{\mathsf{W}}
\newcommand\RR{\mathbb{R}}
\newcommand\NN{\mathbb{N}}
\newcommand\Banach{\mathcal{B}}
\newcommand\ud{\mathrm{d}}
\newcommand\Cont{\mathrm{C}}

\newcommand{\abs}[1]{\left\lvert#1\right\rvert} 
\newcommand{\norm}[1]{\lVert#1\rVert}
\newcommand\Span{\mathrm{span}}
\begin{document}
\title{Regularized Learning for Partial Differential Equations by Nonlinear-Functional Data}

\author[Q.~Ye]{Qi Ye\affil{1,2,3}\corrauth}
\address{\affilnum{1}\ School of Mathematical Sciences, South China Normal University, Guangzhou 510631, P.R. China. \\
\affilnum{2}\ Key Laboratory of Mathematical Foundation and Computation in Nonlinear Sciences of Guangdong Higher Education Institutes, South China Normal University, Guangzhou 510631, P.R. China. \\
\affilnum{3}\ Guangdong Key Laboratory of Applied Mathematics and Artificial Intelligence, Guangzhou 510520, P.R. China. 
}
\email{{\tt yeqi@m.scnu.edu.cn} (Q.~Ye)}


\begin{abstract}
In this article, we extend the theory of regularized learning in Banach spaces from linear-functional data to nonlinear-functional data. 
Nonlinear-functional data are interpreted as information obtained from local observations of nonlinear models. 
By extending the pseudo-approximation and convergence theorems, we establish the weak* convergence of learning solutions trained on nonlinear-functional data. 
Moreover, we derive local error bounds for learning solutions using testing data arising from distinct subdomains of application problems.
Finally, we illustrate the construction of learning solutions to nonlinear partial differential equations through several representative examples, including steady-state Allen–Cahn equations, Lane–Emden equations, and Monge–Ampère equations.
\end{abstract}


\maketitle

\section{Introduction}

In our recent paper~\cite{Ye2025}, we introduced a meta-framework of machine learning to investigate regularized learning for linear-functional data.
This framework proceeds in three principal steps such as moving from the underlying original problem to an identifiable learning model using observed or simulated data, and subsequently converting the infinite-dimensional learning formulation into a computationally tractable finite-dimensional optimization problem.
The pivotal technical foundation of this theoretical framework resides in  
the integration of approximation theory, optimization theory, and regularization theory,
thereby systematically addressing fundamental challenges in learning theory, including interpretability, non-convexity and non-smoothness, as well as generalization and overfitting.
Through the regularized learning, we have already constructed approximate solutions to the Poisson equation from linear-functional data.

Now we extend the theory of regularized learning in~\cite{Ye2025} to solve partial differential equations from nonlinear-functional data.
The nonlinear-functional data are regarded as the observation and discretization of the unknown target system.
In fact, the nonlinear-functional data comprise linear-functional data and explicitly computable nonlinear functions
driven from the nonlinear models.
Next, the regularized learning provides a computationally efficient and tractable numerical tool to construct approximate solutions from the nonlinear-functional data. Under the weak* topology, the pseudo-approximation theorem, in conjunction with the convergence theorems, guarantees the weak* convergence of the learning solutions.
In contrast to classical learning theory under strong convergence, the convergence conditions discussed here do not rely on the independent and identically distributed assumption on the training data.
In addition, we generalize the pseudo-approximation theorem for weak* universal approximation to encompass a broader class of neural network architectures than previously established.
Under weak* convergence, 
we further investigate local error bounds for the learning solutions evaluated on the testing data at distinct subdomains arising in multimodal and multiscale problems, while the regularization parameters are adaptively determined from the same testing set.
Finally, we construct the learning solutions of nonlinear partial differential equations using the correlated nonlinear-functional data, such as steady-state Allen–Cahn equations, Lane–Emden equations, and Monge–Ampère equations.

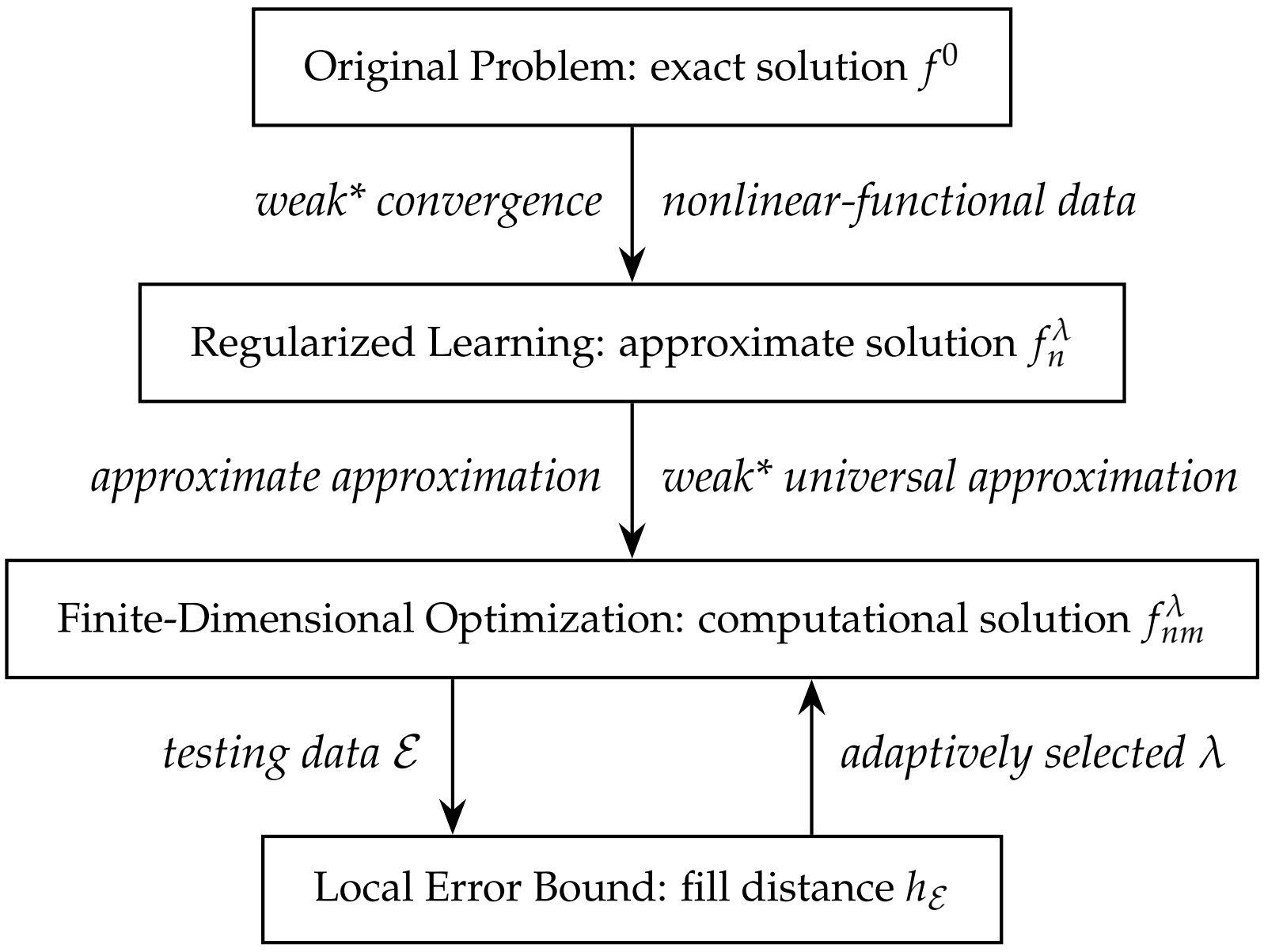
\begin{figure}[htbp]
\centering
\begin{tikzpicture}[
    font=\large,
    box/.style={draw, thick, inner xsep=12pt, inner ysep=8pt},
    flow/.style={-{Stealth[length=3mm]}, thick},
    lab/.style={font=\itshape}
]

\node[box] (orig) {\small Original Problem: exact solution $f^{0}$};

\node[box, below=13mm of orig] (reg)
  {\small Regularized Learning: approximate solution $f_{n}^{\lambda}$};

\node[box, below=13mm of reg] (opt)
  {\small Finite-Dimensional Optimization: computational solution $f_{nm}^{\lambda}$};

\node[box, below=13mm of opt] (err)
  {\small Local Error Bound: fill distance $h_{\Test}$};

\draw[flow] (orig) -- (reg)
  node[midway, lab, left=3pt]  {weak* convergence}
  node[midway, lab, right=3pt] {nonlinear-functional data};

\draw[flow] (reg) -- (opt)
  node[midway, lab, left=3pt] {approximate approximation}
  node[midway, lab, right=3pt] {weak* universal approximation};

\draw[flow] ([xshift=-1.5cm]opt.south) -- ([xshift=-1.5cm]err.north)
  node[midway, lab, left=3pt] {testing data $\Test$};

\draw[flow] ([xshift=1.5cm]err.north) -- ([xshift=1.5cm]opt.south)
  node[midway, lab, right=3pt] {adaptively selected $\lambda$};

\end{tikzpicture}
\end{figure}

\section{Nonlinear-Functional Data and Multi-Loss Functions}\label{sec:DataLoss}

In this section, we propose a novel framework for nonlinear-functional data, grounded in the theoretical foundation of linear-functional data in \cite{Ye2025}.

Let $\Banach$ be a Banach space and let $\Banach^{\ast}$ be a dual space of $\Banach$.
We denote norms of $\Banach$ and $\Banach^{\ast}$ by $\norm{\cdot}$ and $\norm{\cdot}_{\ast}$, respectively, and a dual bilinear product of $\Banach$ and $\Banach^{\ast}$ by $\langle\cdot,\cdot\rangle$.
Moreover, the dual bilinear product $\langle\cdot,\cdot\rangle$ is extended to
\[
\langle f,\vxi^{\ast}\rangle:=\left(\langle f,\xi^{\ast}_{1}\rangle,\langle f,\xi^{\ast}_{2}\rangle,\cdots,\langle f,\xi^{\ast}_{N}\rangle\right)\in\RR^N,
\]
where $f\in\Banach$ and $\vxi^{\ast}=\left(\xi_{1}^{\ast},\xi_{2}^{\ast},\cdots,\xi_{N}^{\ast}\right)$
composed of $\xi_{1}^{\ast},\xi_{2}^{\ast},\ldots,\xi_{N}^{\ast}\in\Banach^{\ast}$.
As stated in \cite[Section~2.1]{Ye2025},
we say that $\Banach_{\ast}$ is a \emph{predual space} of $\Banach$ if $\Banach_{\ast}$ is a complete subspace of $\Banach^{\ast}$ under the induced norm
and the dual space of $\Banach_{\ast}$ is isometrically isomorphic to $\Banach$, that is, $\left(\Banach_{\ast}\right)^{\ast}\cong\Banach$.
Thus, $\Banach_{\ast}$ guarantees that
the weak* topology of $\Banach$ is introduced by the topologizing family $\Banach_{\ast}$, and
all weak* characteristics hold true on $\Banach$.
We say that a net $\left(f_{\alpha}\right)\subseteq\Banach$ weakly* converges to an element $f\in\Banach$ if and only if
$\lim_{\alpha}\langle f_{\alpha},\xi^{\ast}\rangle=\langle f,\xi^{\ast}\rangle$ for all $\xi^{\ast}\in\Banach_{\ast}$.
For example, the predual space of the total variation space $\Measure\left(\RR^d\right)$ is $\Cont_0\left(\RR^d\right)$.
In this article, we assume that $\Banach$ \emph{always} has a predual space $\Banach_{\ast}$ for convenience.

In our recent papers~\cite{HuangLiuTanYe2020,Ye2025}, we extend classical input data
\[
x_1,x_2,\ldots,x_N\in\Omega\subseteq\RR^d,
\]
to \emph{linear-functional data}
\[
\xi_{1}^{\ast},\xi_{2}^{\ast},\ldots,\xi_{N}^{\ast}\in\Banach_{\ast}\subseteq\Banach^{\ast}.
\]
For examples, linear-functional data can be a point evaluation functional, a partial differentiation,
and a measure integral,
that is, $\langle f,\xi^{\ast}\rangle:=f(x)$, $\langle f,\xi^{\ast}\rangle:=\partial f(x)$, and
$\langle f,\xi^{\ast}\rangle:=\int_{\Omega}f(x)\mu(\ud x)$.
Specially for reproducing kernel Banach spaces, a vector $x$ is equivalently transferred to a point evaluation functional $\delta_{x}$.

For any set $\Aset$, we denote that $\Aset^N:=\prod_{k=1}^{N}\Aset$, where $N\in\NN$.
Regarding nonlinear learning models, we investigate a functional composed of a vector of linear functionals and a continuous function, that is,
\[
\vxi^{\ast}|\psi\in\Banach_{\ast}^{p}\times\Cont\left(\RR^p\right),
\]
where $p\in\NN$.
Thus, we define a map on $\Banach$ and $\Banach_{\ast}^p\times\Cont\left(\RR^p\right)$, that is,
\[
\langle\!\langle f,\vxi^{\ast}|\psi \rangle\!\rangle:=
\psi\left( \langle f,\vxi^{\ast} \rangle\right),
\quad\text{for }f\in\Banach.
\]
By the construction, we call $\vxi^{\ast}|\psi$ a \emph{functional data}.
To simplify the notations, the map $\langle\!\langle \cdot,\cdot \rangle\!\rangle$ is adaptive to any $p\in\NN$.
For example of the steady-state Allen–Cahn equation, we have
\[
\langle\!\langle f,\vxi^{\ast}|\psi \rangle\!\rangle:=
-\epsilon^2\Delta f(x)+f(x)^3-f(x),\quad\text{for }f\in\Cont^{2,1/2}\left(\Omega\right),
\]
where $\vxi^{\ast}:=\left(\delta_{x}\circ\Delta,\delta_{x}\right)$ 
and $\psi\left(s_1,s_2\right):=-\epsilon^2s_1^2+s_2^3-s_2$.
Specially, if $\psi$ is a linear function, then $\vxi^{\ast}|\psi$ is equal to a linear functional in $\Banach_{\ast}$.
This shows that linear-functional data is a special case of functional data.
If $\psi$ is nonlinear, then $\vxi^{\ast}|\psi$ is a nonlinear-functional, and thus $\vxi^{\ast}|\psi$ is a \emph{nonlinear-functional data}.
In other words, ``nonlinear'' here simply means that the map $\langle\!\langle\cdot,\cdot\rangle\!\rangle$
is not bilinear.

Let
\[
\Input:=\bigcup_{p\in\NN}\Banach_{\ast}^p\times\Cont\left(\RR^p\right),
\]
and $\Output$ be a collection of all output elements dependent on various machine learning problems.
Clearly, $\Input$ or $\Output$ may not be a linear space.
In this article, we consider \emph{training data}
\begin{equation}\label{eq:TrainData}
\left(\vxi_{n1}^{\ast}|\psi_{n1},y_{n1}\right),
\left(\vxi_{n2}^{\ast}|\psi_{n2},y_{n2}\right),\ldots,
\left(\vxi_{nN_n}^{\ast}|\psi_{nN_n},y_{nN_n}\right)\in\Input\times\Output,
\quad\text{for all }n\in\NN.
\end{equation}
Let $\NN_N:=\left\{1,2,\ldots,N\right\}$. 
Usually $N_n\to\infty$ when $n\to\infty$,
and $\psi_{nk}$ is defined on a different dimensional space $\RR^{p_{nk}}$ related to the elements of
$\vxi_{nk}^{\ast}=\big(\xi_{nk1}^{\ast},\xi_{nk2}^{\ast},,\cdots,\xi_{nkp_{nk}}^{\ast}\big)$ for any $k\in\NN_{N_n}$.
If $\psi_{nk}(s)=s$ for all $k\in\NN_{N_n}$, then the training data is the same as in~\cite{Ye2025}.
To avoid the confusion, the dimensions $p_{n1},p_{n2},\ldots,p_{nN_n}$ are \emph{fixed} here for each $n$th approximation step.

We denote that $M_n:=\sum_{k=1}^{N_n}p_{nk}$. 
Let
\[
\vxi^{\ast}_{n}:=\left(\vxi_{n1}^{\ast},\vxi_{n2}^{\ast},\cdots,\vxi_{nN_n}^{\ast}\right)\in\Banach_{\ast}^{M_n},
\quad
\vpsi_{n}:=\left(\psi_{n1},\psi_{n2},\cdots,\psi_{nN_n}\right)
\in\big(\cup_{p\in\NN}\Cont\left(\RR^p\right)\big)^{N_n},
\]
and
\[
\vy_{n}:=\left(y_{n1},y_{n2},\cdots,y_{nN_n}\right)\in\Output^{N_n}.
\]
Thus, we extend the notations such as
\[
\vxi_{n}^{\ast}|\vpsi_{n}:=
\left(\vxi_{n1}^{\ast}|\psi_{n1},\vxi_{n2}^{\ast}|\psi_{n2},\cdots,\vxi_{nN_n}^{\ast}|\psi_{nN_n}\right)
\in\Input^{N_n},
\]
and
\[
\langle\!\langle f,\vxi_{n}^{\ast}|\vpsi_n \rangle\!\rangle
:=\left(\langle\!\langle f,\vxi_{n1}^{\ast}|\psi_{n1} \rangle\!\rangle,
\langle\!\langle f,\vxi_{n2}^{\ast}|\psi_{n2} \rangle\!\rangle,\cdots,
\langle\!\langle f,\vxi_{nN_n}^{\ast}|\psi_{nN_n} \rangle\!\rangle
\right)\in\RR^{N_n}.
\]
Let
\[
\vpsi_n(\vs):=\left(\psi_{n1}\left(\vs_{n1}\right),
\psi_{n2}\left(\vs_{n2}\right),\cdots,
\psi_{np_{nN_n}}\left(\vs_{nN_n}\right)
\right)\in\RR^{N_n},\quad\text{for }\vs\in\RR^{M_n},
\]
where
\[
\vs_{nk}:=\big(s_{\sum_{j=1}^{k-1}p_{nj}+1},s_{\sum_{j=1}^{k-1}p_{nj}+2},\cdots,s_{\sum_{j=1}^{k}p_{nj}}\big)
\in\RR^{p_{nk}},\quad\text{for any }k\in\NN_{N_n}.
\]
Thus, we have
\[
\langle\!\langle f,\vxi_{n}^{\ast}|\vpsi_n \rangle\!\rangle
=
\vpsi_n\left(\langle f,\vxi_{n}^{\ast}\rangle\right),\quad\text{for }f\in\Banach.
\]
Next, we denote a collection of all training data by
\[
\Data:=\left\{\left(\vxi_{n}^{\ast}|\vpsi_{n},\vy_{n}\right):n\in\NN\right\}.
\]
As stated in \cite[Section~2.2]{Ye2025}, we denote a collection of all input linear-functional data by
\[
\Funset_{\Data}:=\left\{\xi_{nk_nj_{k_n}}^{\ast}:j_{k_n}\in\NN_{p_{nk_n}},~k_n\in\NN_{N_n},~n\in\NN\right\}.
\]
Moreover, we denote a collection of all input functions by
\[
\Psi_{\Data}:=\left\{\psi_{nk_n}:k_n\in\NN_{N_n},~n\in\NN\right\}.
\]
We say that $\Psi_{\Data}$ is \emph{uniformly local Lipschitz continuous} if
for any $\theta>0$, there exists a $B_{\theta}>0$ such that
\[
\abs{\psi_{nk_n}\left(\vs_1\right)-\psi_{nk_n}\left(\vs_2\right)}
\leq B_{\theta}\norm{\vs_1-\vs_2}_{\infty},
\quad\text{for all }\vs_1,\vs_2\in[-\theta,\theta]^{p_{nk_n}},
\]
where $B_{\theta}$ is independent of any $k_n\in\NN_{N_n}$ and $n\in\NN$.
We say that $\Psi_{\Data}$ is \emph{uniformly bounded} at the origin if
there exists a $B_{0}>0$ such that
\[
\abs{\psi_{nk_n}(0)}\leq B_{0},
\]
where $B_{0}$ is independent of any $k_n\in\NN_{N_n}$ and $n\in\NN$.

Based on the training data in Equation~\eqref{eq:TrainData},
we denote a \emph{multi-loss function} by
\begin{equation}\label{eq:lossfun}
\loss_n:\Input^{N_n}\times\Output^{N_n}\times\RR^{N_n}
\to[0,\infty).
\end{equation}
For example, 
\[
\loss_n\left(\vxi_{n}^{\ast}|\vpsi_{n},\vy_n,\vt\right):=
\frac{1}{N_n}\sum_{k=1}^{N_n}L\left(\vxi_{nk}^{\ast}|\psi_{nk},y_{nk},t_k\right),
\quad\text{for }\vt\in\RR^{N_n},
\]
where $L:\Input\times\Output\times\RR\to[0,\infty)$ is a loss function.
As stated in \cite[Section~2.3]{Ye2025}, we say that $\loss_n$ is a \emph{lower semi-continuous, continuous, or convex multi-loss function}
if $\loss_n\left(\vxi_{n}^{\ast}|\vpsi_{n},\vy_n,\cdot\right)$ is lower semi-continuous, continuous, or convex for all 
$\vxi_{n}^{\ast}|\vpsi_{n}\in\Input^{N_n}$ and $\vy_n\in\Output^{N_n}$.
Moreover, we say that $\left\{\loss_n:n\in\NN\right\}$ is 
\emph{uniformly local Lipschitz continuous} if 
for any $\theta>0$, there exists a $C_{\theta}>0$ such that
\[
\sup_{\vxi_{n}^{\ast}|\vpsi_{n}\in\Input^{N_n},\vy_n\in\Output^{N_n}}
\abs{\loss_n\left(\vxi_{n}^{\ast}|\vpsi_{n},\vy_n,\vt_1\right)-\loss_n\left(\vxi_{n}^{\ast}|\vpsi_{n},\vy_n,\vt_2\right)}
\leq C_{\theta}\norm{\vt_1-\vt_2}_{\infty},
\]
for all $\vt_1,\vt_2\in[-\theta,\theta]^{N_n}$, where $C_{\theta}$ is independent of any $n\in\NN$.
Specially, if all elements of $\vpsi_n$ are linear functions, then $\loss_n$ is the same multi-loss function as in \cite{Ye2025}. This shows that the multi-loss function for nonlinear-functional data is the extension of the multi-loss function for linear-functional data.

\begin{remark}
In learning algorithms of nonlinear partial differential equations,
the input data can be viewed as a discretization of the nonlinear operators.
Different from many current works of PINNS and KANS, the information of models are embedded into the nonlinear-functional data, 
and the loss functions focus on the assessments of the experimental and simulated data across various classes. This gives another way to integrate the data-driven and model-driven (model-based) methods in our next works.
\end{remark}

\section{Regularized Learning for Nonlinear-Functional Data}\label{sec:RegLearn}

As stated in \cite[Section~3]{Ye2025}, we formulated regularized learning in three steps such as starting from an unknown or complex original problem, constructing an approximate model in a infinite-dimensional space from observed data, and transforming it into a computable finite-dimensional optimization problem.

Let $\risk:\Banach\to[0,\infty)$ be an \emph{expected risk function}.
In the first step, our primary objective is to identify an \emph{exact solution} $f^0$ to minimize the expected risks (errors) over a Banach space $\Banach$, that is,
\begin{equation}\label{eq:TRM}
\risk\big(f^0\big)=
\inf_{f\in\Banach}\risk(f).
\end{equation}
Let $\Sset^{0}\left(\Banach\right)$ be the collection of all minimizers of Optimization \eqref{eq:TRM}.
Thus, $f^0\in\Sset^{0}\left(\Banach\right)$.

In the second step, for any $n$th approximation step, the training data 
$\left(\vxi_{n}^{\ast}|\vpsi_{n},\vy_{n}\right)$ in Equation (\ref{eq:TrainData}) and the multi-loss function $\loss_n$ in Equation (\ref{eq:lossfun}) are used to construct an \emph{empirical risk function} $\risk_n$, that is,
\[
\risk_{n}(f):=
\loss_n\left(\vxi_{n}^{\ast}|\vpsi_{n},\vy_{n},\langle\!\langle f,\vxi_{n}^{\ast}|\vpsi_n \rangle\!\rangle\right)
=\loss_n\left(\vxi_{n}^{\ast}|\vpsi_{n},\vy_{n},\vpsi_n\left(\langle f,\vxi_{n}^{\ast}\rangle\right)\right),
\quad\text{for }f\in\Banach.
\]
Let $\regfun:[0,\infty)\to[0,\infty)$ be a continuous strictly increasing function such that $\regfun\left(r\right)\to\infty$ when $r\to\infty$. 
To mitigate overfitting and enhance generalization, we determine an \emph{approximate solution} $f_{n}^{\lambda}$ to minimize the regularized empirical risks over $\Banach$, that is,
\begin{equation}\label{eq:RERM}
\risk_{n}\big(f_{n}^{\lambda}\big)
+\lambda\regfun\big(\norm{f_{n}^{\lambda}}\big)
=
\inf_{f\in\Banach}
\risk_{n}(f)
+\lambda\regfun\left(\norm{f}\right),
\end{equation}
where $\lambda>0$ is a regularization parameter.
Here, the regularization function $\regfun$ is fixed when the regularized learning model is determined.
Let $\Sset_{n}^{\lambda}\left(\Banach\right)$ be a collection of all minimizers of Optimization \eqref{eq:RERM}.
Thus, $f_{n}^{\lambda}\in\Sset_{n}^{\lambda}\left(\Banach\right)$.

As stated in \cite[Section~4.3]{Ye2025}, the first and second steps are connected by the convergence theorems such that 
the approximate solutions converge to the exact solution, that is,
$f^{0}\approx f_{n}^{\lambda}$. 
Now we restudy the \emph{convergence theorems} of the approximate solutions in Theorems~\ref{Thm:ConvThm}, \ref{Thm:ConvThm-subnet}, and \ref{Thm:ConvThm-lambda} for nonlinear-functional data. 
Investigating convergence conditions, we assume that
\begin{itemize}
\item[(I)] $\risk_n$ converges pointwise to $\risk$ when $n\to\infty$,
\item[(II)] $\Funset_{\Data}$ is relatively compact in $\Banach_{\ast}$,
\item[(III)] $\Psi_{\Data}$ is uniformly local Lipschitz continuous and uniformly bounded at the origin,
\item[(IV)]  $\left\{\loss_n:n\in\NN\right\}$ is uniformly local Lipschitz continuous.
\end{itemize}
Condition (I) is dependent on $\risk$ regarded as the assumption of practical applications, while Conditions (II-IV) are independent on $\risk$. Conditions (II-III) are regarded as the assumptions of training data, and Condition (IV) is regarded as the assumption of loss functions.
Obviously, Condition (I) is the same as Condition (I) stated in \cite[Section~4.3]{Ye2025}.
Lemma~\ref{Lm:Loss-ULLC} ensures that Conditions (II-IV) imply Condition (II) stated in \cite[Section~4.3]{Ye2025}.
Intuitively, Condition (III) essentially incorporates the structure of the training data into the loss functions.
As illustrated by our examples, the nonlinear-functional data are intrinsically governed by the structure of the underlying nonlinear partial differential equations, and consequently, the construction of the associated loss functions is universal and extensible to diverse classes of nonlinear differential equations.

Let $\big(f_n^{\lambda}\big)$ be a net
with a directed set
$\NN\times\RR_{+}$ such that
$(n_1,\lambda_1)\succeq(n_2,\lambda_2)$ if $n_1\geq n_2$ and $\lambda_1\leq\lambda_2$.
Thus, $\lim_{(n,\lambda)}(n,\lambda)=(\infty,0)$.
Since $\Sset_{n}^{\lambda}\left(\Banach\right)$ may have various elements, 
$f_{n}^{\lambda}$ is an arbitrarily chosen element when $n,\lambda$ are given.

\begin{theorem}\label{Thm:ConvThm}
Suppose that Conditions (I-IV) hold true.
If $\Sset^{0}\left(\Banach\right)$ is nonempty, then there exists a weakly* convergent bounded subnet $\big(f_{n_{\alpha}}^{\lambda_{\alpha}}\big)$ of $\big(f_n^{\lambda}\big)$ to an element $f^0\in\Sset^0\left(\Banach\right)$ such that
\[
\text{(i) }\risk\big(f^0\big)=\lim_{\alpha}\risk\big(f_{n_{\alpha}}^{\lambda_{\alpha}}\big),\quad
\text{(ii) }\norm{f^0}=\lim_{\alpha}\norm{f_{n_{\alpha}}^{\lambda_{\alpha}}},
\]
and
\[
\text{(iii) }\norm{f^0}=\inf\left\{\norm{g^0}:
g^0\in\Sset^0\left(\Banach\right)\right\}.
\]
\end{theorem}

\begin{theorem}\label{Thm:ConvThm-subnet}
Suppose that Conditions (I-IV) hold true.
If
$\big(f_{n_{\alpha}}^{\lambda_{\alpha}}\big)$ is a weakly* convergent bounded subnet of $\big(f_n^{\lambda}\big)$ to an element $f^0$,
then $f^0\in\Sset^0\left(\Banach\right)$ such that
\[
\text{(i) }\risk\big(f^0\big)=\lim_{\alpha}\risk\big(f_{n_{\alpha}}^{\lambda_{\alpha}}\big).
\]
Moreover, if
\begin{equation}\label{eq:add-cond-weak-net}
\lim_{\alpha}
\frac{1}{\lambda_{\alpha}}
\sup_{\xi^{\ast}\in\Funset_{\Data}}
\abs{\langle f^0-f_{n_{\alpha}}^{\lambda_{\alpha}},\xi^{\ast}\rangle}
=0,
\end{equation}
then
\[
\text{(ii) }\norm{f^0}=\lim_{\alpha}\norm{f_{n_{\alpha}}^{\lambda_{\alpha}}}.
\]
\end{theorem}

\begin{theorem}\label{Thm:ConvThm-lambda}
Suppose that Conditions (I-IV) hold true.
If $\Sset^0\left(\Banach\right)=\left\{f^0\right\}$
and $\left(\lambda_n\right)$ is a decrease sequence to $0$ such that
\begin{equation}\label{eq:add-cond-strong-seq}
\lim_{n\to\infty}\frac{\risk_n\left(f^0\right)}{\lambda_n}=0,
\end{equation}
then
$\big(f_{n}^{\lambda_n}\big)$ is a weakly* convergent bounded sequence to $f^0$
such that
\[
\text{(i) }\risk\big(f^0\big)=\lim_{n\to\infty}\risk\big(f_{n}^{\lambda_n}\big),\quad
\text{(ii) }\norm{f^0}=\lim_{n\to\infty}\norm{f_{n}^{\lambda_n}}.
\]
\end{theorem}

Let $\Nueral_m$ be a subset of $\Banach$ such that there exists a surjection $\Gamma_m$ from $\Omega_m$ onto $\Nueral_m$,
where $\Omega_m\subseteq\RR^{N_m}$ and $m,N_m\in\NN$. In the third step, 
we investigate an \emph{approximately approximate solution} $f_{nm}^{\lambda}$ to minimize the regularized empirical risks over $\Nueral_m$, that is,
\begin{equation}\label{eq:RERM-App}
\risk_{n}\big(f_{nm}^{\lambda}\big)
+\lambda\regfun\big(\norm{f_{nm}^{\lambda}}\big)
=
\inf_{f\in\Nueral_m}
\risk_{n}(f)
+\lambda\regfun\left(\norm{f}\right).
\end{equation}
Let $\Sset_{n}^{\lambda}\left(\Nueral_m\right)$ be a collection of all minimizers of Optimization \eqref{eq:RERM-App}.
Thus, $f_{nm}^{\lambda}\in\Sset_{n}^{\lambda}\left(\Nueral_m\right)$.
Moreover, we can utilize some finite parameters $\vomega_m\in\Omega_m$ to represent $f_{nm}^{\lambda}$, that is, $f_{nm}^{\lambda}=\Gamma_m\left(\vomega_m\right)$,
where $\vomega_m$ is solved by an equivalent finite-dimensional transformation of Optimization \eqref{eq:RERM-App}, specifically,
\begin{equation}\label{eq:RERM-App-par}
\inf_{\vomega\in\Omega_m}\loss_n\left(\vxi_{n}^{\ast}|\vpsi_{n},\vy_{n},\langle\!\langle \Gamma_m\left(\vomega\right),\vxi_{n}^{\ast}|\vpsi_n \rangle\!\rangle\right)+
\lambda\regfun\left(\norm{\Gamma_m\left(\vomega\right)}\right).
\end{equation}
As stated in \cite[Section~4.3]{Ye2025}, the second and third steps are connected by the pseudo-approximation theorems
such that $f_{n}^{\lambda}\approx f_{nm}^{\lambda}$. 
From another perspective, the pseudo-approximation theorem guarantees that Optimization \eqref{eq:RERM-App} is approximate to Optimization \eqref{eq:RERM} such that the learning solutions are computable and tractable through Optimization \eqref{eq:RERM-App-par}.

To strengthen the results of the pseudo-approximation theorem in \cite[Section~4.2]{Ye2025}, we relaxed the original condition for universal approximation.
We say that $\left\{\Nueral_m:m\in\NN\right\}$ satisfies \emph{weak* universal approximation} in $\Banach$
if for any $f\in\Banach$, there exists a weakly* convergent sequence $\left(g_m\right)$ to $f$ 
such that $g_m\in\Nueral_m$ for all $m\in\NN$ and $\norm{g_m}\to\norm{f}$ when $m\to\infty$.
Obviously, if $\left\{\Nueral_m:m\in\NN\right\}$ satisfies universal approximation, then $\left\{\Nueral_m:m\in\NN\right\}$ satisfies weak* universal approximation.
For example, we look at $\Nueral_m:=\Span\left\{\delta_{x_{k}}:k\in\NN_m\right\}$ in $\Measure(\Omega)$, where $\Omega\subseteq\RR^d$ is compact. In this case, $\left\{\Nueral_m:m\in\NN\right\}$ does not satisfy universal approximation for any choice of data points,
while $\left\{\Nueral_m:m\in\NN\right\}$ satisfies weak* universal approximation if $\left\{x_{m}:m\in\NN\right\}$ is dense in $\Omega$. Thus, the condition for weak* universal approximation aligns with Bach's convex neural network framework in \cite{Bach2017}.

Let $\big(f_{nm}^{\lambda}\big)$ be a net with a directed set $\NN$ in its usual order, that is, $m_1\succeq m_2$ if $m_1\geq m_2$. Since $\Sset_{n}^{\lambda}\left(\Nueral_m\right)$ may have various elements, 
$f_{nm}^{\lambda}$ is an arbitrarily chosen element when $m$ is given.

\begin{theorem}\label{Thm:App}
Suppose that nonempty $\Nueral_m$ is weakly* closed for all $m\in\NN$.
Further suppose that $\cap_{m\in\NN}\Nueral_m$ is nonempty and
$\left\{\Nueral_m:m\in\NN\right\}$ satisfies weak* universal approximation in $\Banach$.
If $\loss_n$ is a continuous multi-loss function, then there exists a weakly* convergent bounded subnet $\big(f_{nm_{\alpha}}^{\lambda}\big)$ of $\big(f_{nm}^{\lambda}\big)$ to an element $f_n^{\lambda}\in\Sset_{n}^{\lambda}\left(\Banach\right)$ such that
\[
\text{(i) }\risk_n\big(f_n^{\lambda}\big)+\lambda\regfun\big(\norm{f_n^{\lambda}}\big)
=\lim_{\alpha}\risk_n\big(f_{nm_{\alpha}}^{\lambda}\big)+\lambda\regfun\big(\norm{f_{nm_{\alpha}}^{\lambda}}\big),
\]
and
\[
\text{(ii) }\norm{f_n^{\lambda}}=\lim_{\alpha}\norm{f_{nm_{\alpha}}^{\lambda}}.
\]
\end{theorem}

\begin{remark}
If $\Nueral_m$ is not weakly* closed, then $\Nueral_m$ is substituted into its weak* closure to 
reconstruct Optimization \eqref{eq:RERM-App} for the existence of the minimizer.
In this case, if for any new minimizer there exists an original minimizing net that weakly* converges to it,
then $f_{nm_{\alpha}}$ can still be computed approximately by solving Optimization \eqref{eq:RERM-App}.
\end{remark}

As demonstrated in \cite{Ye2025}, the exact solutions are globally approximated by machine learning algorithms that maintain local interpretability through nonlinear-functional data.
The local interpretability is not restricted to the conventional approach of locality characterized by small partitioned regions.
This provides a new understanding of local interpretability
in terms of distinct subdomains arising in multimodal and multiscale problems.
Based on the characteristics of weak* convergence, we additionally introduce the local error bounds of the approximations through testing data.
Here, the testing data can be viewed as experimental or simulated observations arising from various application subdomains
such as medical images, clinical narratives, atmospheric circulation, cyclonic vortices, and so on.
As established by the convergence and pseudo-approximation theorems, there exists the computationally tractable learning solutions 
$\big(f_{n_{\alpha}m_{\alpha}}^{\lambda_{\alpha}}\big)$, which
approximate the exact solution $f^0$ with respect to the weak* topology, that is,
$\lim_{\alpha}\langle f_{n_{\alpha}m_{\alpha}}^{\lambda_{\alpha}},\xi^{\ast}\rangle=\langle f^0,\xi^{\ast}\rangle$ for all $\xi^{\ast}\in\Banach_{\ast}$.
Since the weak* convergence only guarantees the pointwise convergence at each observation,
any globally convergent rate is not taken into consideration in this article.
Finally, we study the local convergence rate on a compact set $\Funset$ in $\Banach_{\ast}$.
We look at \emph{testing data}
\[
\Test:=\left\{\left(\zeta_1^{\ast},z_1\right),\left(\zeta_2^{\ast},z_2\right),
\ldots,\left(\zeta_M^{\ast},z_M\right)\right\}\subseteq\Funset\times\Output,
\]
where $z_k$ represents output data from $f^0$ at $\xi_k^{\ast}$ with noise $\epsilon_k$, that is,
\[
z_k:=\langle f^0,\zeta_k^{\ast}\rangle+\epsilon_k,\quad\text{for all }k\in\NN_M.
\]
Let
\[
q_{\Test}:=\max_{k\in\NN_M}\abs{z_k-\langle f_{n_{\alpha}m_{\alpha}}^{\lambda_{\alpha}},\zeta_k^{\ast}\rangle},
\quad
\tau_{\Test}:=\max_{k\in\NN_M}\abs{\epsilon_k}.
\]
Similar as the techniques of hill distances for meshfree approximation in \cite[Section~14]{Fasshauer2007},
we denote that
\[
h_{\Test}:=\sup_{\xi^{\ast}\in\Funset}\min_{k\in\NN_M}\norm{\xi^{\ast}-\zeta_k^{\ast}}_{\ast}.
\]
Thus, the testing data are used to evaluate the \emph{local error bounds} of $f_{n_{\alpha}m_{\alpha}}^{\lambda_{\alpha}}$.
By the part (ii) of the convergence and pseudo-approximation theorems, it is straightforward to verify that $\norm{f_{n_{\alpha}m_{\alpha}}^{\lambda_{\alpha}}}\leq\norm{f^0}+1$ when $\alpha$ is sufficiently large.

\begin{theorem}\label{Thm:Error}
If $\norm{f_{n_{\alpha}m_{\alpha}}^{\lambda_{\alpha}}}\leq\norm{f^0}+1$, then
\[
\sup_{\xi^{\ast}\in\Funset}\abs{\langle f^0-f_{n_{\alpha}m_{\alpha}}^{\lambda_{\alpha}},\xi^{\ast}\rangle}
\leq C_0h_{\Test}+q_{\Test}+\tau_{\Test},
\]
where $C_0:=2\norm{f^0}+1$.
\end{theorem}

If $n$ and $m$ are fixed, then Theorem~\ref{Thm:Error} implies that the regularization parameter $\lambda$ is adaptively determined from the testing data
such that $q_{\Test}$ is sufficiently small.

\begin{remark}
When the testing data are close to the training data and the noise level is sufficiently low,
it follows that $q_{\Test}\approx0$ and $\tau_{\Test}\approx0$. 
Theorem~\ref{Thm:Error} ensures that
\[
\sup_{\xi^{\ast}\in\Funset}\abs{\langle f^0-f_{n_{\alpha}m_{\alpha}}^{\lambda_{\alpha}},\xi^{\ast}\rangle}\lesssim C_0h_{\Test}.
\]
By Sobolev inequalities, we may improve convergence order for different Sobolev norms
such as in \cite[Section~15]{Fasshauer2007}. 
\end{remark}

\section{Learning Solutions of Partial Differential Equations}\label{sec:PDE}

Now we study the approximate solutions of various nonlinear partial differential equations through nonlinear-functional data using the regularized learning methods including steady-state Allen–Cahn equations, Lane–Emden equations, and Monge–Ampère equations. 

Let $\Banach:=\Cont^{2,1/2}(\Omega)$, where $\Omega\subseteq\RR^d$ is connected and compact. Thus, $\Banach_{\ast}$ is isometrically isomorphic to the Besov space $\Banach_{1,1}^{-5/2}(\Omega)$.
This shows that $\delta_{x}\circ\partial^{\beta}\in\Banach_{\ast}$ for any $x\in\Omega$ and $\abs{\beta}\leq2$, where $\beta\in\NN_0^d$. Moreover, Lemma~\ref{Lm:Compact} ensures that $\left\{\delta_{x_n}\circ\partial^{\beta}:n\in\NN\right\}$ is relatively compact in $\Banach_{\ast}$ for any $\left\{x_n:n\in\NN\right\}\subseteq\Omega$.
Clearly, $\Output:=\RR$ for real partial differential equations.
 
We choose two increasing sequences $\left(V_m\right)\subseteq\RR_{+}$ and $\left(\kappa_m\right)\subseteq\NN$ such that $V_m\to\infty$ and $\kappa_m\to\infty$ when $m\to\infty$.
Let $\sigma$ be an activation function such that $\sigma\in\Cont^3(\RR)$. 
Thus, we construct multi-layer neural networks with $m$ coefficients, that is,
\[
f_{ml}(x):=\vW_{ml}\vsigma\left(\vW_{m(l-1)}\vsigma\left(\cdots\vsigma\left(\vW_{m1}x+b_{m1}\right)\cdots\right)+b_{m(l-1)}\right)+b_{ml},
\quad\text{for }x\in\Omega,
\]
where $\vsigma$ is a duplication of $\sigma$ adaptive to various dimension,
$\vW_{mk}\in[-V_m,V_m]^{d_{mk}\times d_{m(k-1)}}$, $b_{mk}\in[-V_m,V_m]^{d_{mk}}$, $d_{mk}\leq\kappa_m$ for $k\in\NN_{l-1}$, $d_{m0}:=d$, $d_{ml}:=1$, and $l\leq m$. 
This shows that the number of parameters of $f_{ml}$ is $\sum_{k=1}^{l}d_{mk}d_{m(k-1)}+\sum_{k=1}^{l}d_{mk}$. 
Let $\Nueral_{m}$ be the collection of all $f_{ml}$. Here, if $W_{ml}=0$ and $b_{ml}=0$, then $f_{ml}$ is viewed as $f_{m(l-1)}$ such that the surjection $\Psi_m$ is well-defined.
Thus, $N_m:=(m-2)\kappa_m^2+(m+d)\kappa_m+1$ and $\Omega_m:=[-V_m,V_m]^{N_m}$ when $m\geq2$.
Since the depth and width of $f_{ml}$ are bounded and the parameters of $f_{ml}$ are chosen from the compact set,
$\Nueral_{m}$ is weakly* closed.
Moreover, $\Nueral_{m}\subseteq\Banach$ and $\Nueral_{m-1}\subseteq\Nueral_{m}$ for all $m\in\NN$. According to the characteristics of Hölder spaces,
$\left\{\Nueral_{m}:m\in\NN\right\}$ satisfies weak* universal approximation, while $\left\{\Nueral_{m}:m\in\NN\right\}$ does not satisfy universal approximation.
In the following examples, we will investigate how to use the neural networks to approximate the solutions of partial differential equations by the theory of regularized learning.

\begin{example}\label{Exa:AC}
Let $\Omega$ be the closed unit ball of $\RR^d$.
Thus, the unit outward normal vector $\nu(\rho)$ to the boundary $\partial\Omega$ satisfies that $\nu(\rho)=\rho$ for all $\rho\in\partial\Omega$. This shows that $\partial_{\nu}f(\rho)=\rho\cdot\nabla f(\rho)$ for all $\rho\in\partial\Omega$, where $\nabla$ is a gradient and ``$\cdot$'' represents the dot product.
We study a steady-state Allen–Cahn equation with Neumann boundary, that is,
\[
\left\{
\begin{aligned}
-\varepsilon^2\Delta u+u^3-u&=g,&\text{in }\Omega,\\
\partial_{\nu}u&=h,&\text{on }\partial\Omega,
\end{aligned}
\right.
\]
where $\Delta$ is a Laplace differential operator, $\varepsilon>0$, $g\in\Cont(\Omega)$, and $h\in\Cont(\partial\Omega)$.
Suppose that the steady-state Allen–Cahn equation exists a strong solution $u\in\Banach$.

Let an expected risk function
\[
R(f):=\int_{\Omega}\abs{-\varepsilon^2\Delta f(x)+f(x)^3-f(x)-g(x)}^2\ud x+\int_{\partial\Omega}\abs{\partial_{\nu}f(\rho)-h(\rho)}^2\ud S,
\]
for $f\in\Banach$.
Thus, $R(u)=0$. It implies that $u$ is a minimizer of Optimization~\eqref{eq:TRM}, that is, $u\in\Sset^{0}\left(\Banach\right)$.

Next, we look at nonlinear-functional data from the steady-state Allen–Cahn equation.
Let $x_{n1}:=T(\eta_{n1}),x_{n2}:=T(\eta_{n2}),\ldots,x_{nn}:=T(\eta_{nn})\in\Omega$ where $T:[0,1]^d\to\Omega$ is a volume-preserving transformation and $\eta_{n1},\eta_{n2},\ldots,\eta_{nn}\in[0,1]^d$ are Halton points.
Let $\rho_{n1},\rho_{n2},\ldots,\rho_{nn}\in\partial\Omega$ be Sobol points. Therefore, we have
\[
\int_{\Omega}G(x)\ud x=\lim_{n\to\infty}\frac{\pi^{d/2}}{n\Gamma(d/2+1)}\sum_{k=1}^{n}G(x_{nk}),\quad
\int_{\partial\Omega}H(\rho)\ud S=\lim_{n\to\infty}\frac{2\pi^{d/2}}{n\Gamma(d/2)}\sum_{k=1}^{n}H(\rho_{nk}),
\]
where $G\in\Cont(\Omega)$ and $H\in\Cont(\partial\Omega)$. Let
\[
\psi_{nk}\left(s_1,s_2\right):=-\varepsilon^2s_1+s_2^3-s_2,\quad\text{for }s_1,s_2\in\RR\text{ and }k\in\NN_n,
\]
and
\[
\psi_{n(n+k)}\left(\vs\right):=\rho_{nk}\cdot\vs,\quad\text{for }\vs\in\RR^d\text{ and }k\in\NN_n.
\]
Therefore, we have the input training data
\[
\vxi_{n1}^{\ast}|\psi_{n1},\vxi_{n2}^{\ast}|\psi_{n2},\ldots,\vxi_{nn}^{\ast}|\psi_{nn},
\vxi_{n(n+1)}^{\ast}|\psi_{n(n+1)},\vxi_{n(n+2)}^{\ast}|\psi_{n(n+2)},\ldots,\vxi_{nN_n}^{\ast}|\psi_{nN_n},
\]
and the output training data
\[
y_{n1},y_{n2},\ldots,y_{nn},y_{n(n+1)},y_{n(n+2)},\ldots,y_{nN_n},
\]
where $N_n:=2n$,
\[
\vxi_{nk}^{\ast}:=\left(\delta_{x_{nk}}\circ\Delta,\delta_{x_{nk}}\right),
\quad
\vxi_{n(n+k)}^{\ast}:=\delta_{\rho_{nk}}\circ\nabla,
\]
and
\[
y_{nk}:=g\left(x_{nk}\right),\quad y_{n(n+k)}:=h\left(\rho_{nk}\right).
\]
for $k\in\NN_n$.
A direct check confirms that $\Funset_{\Data}$ and $\Psi_{\Data}$ satisfy Condition (I) and (III), respectively.

Now we construct a multi-loss function
\[
\loss_n\left(\vxi_{n}^{\ast}|\vpsi_{n},\vy_n,\vt\right):=
\frac{1}{n}\sum_{k=1}^nL_1\left(\vxi_{nk}^{\ast}|\psi_{nk},y_{nk},t_{k}\right)
+\frac{1}{n}\sum_{k=1}^nL_2\big(\vxi_{n(n+k)}^{\ast}|\psi_{n(n+k)},y_{n(n+k)},t_{n+k}\big),
\]
for $\vt\in\RR^{N_n}$, where
\[
L_1\left(\vxi^{\ast}|\psi,y,t\right):=\frac{\pi^{d/2}}{\Gamma(d/2+1)}\abs{t-y}^2,\quad
L_2\left(\vxi^{\ast}|\psi,y,t\right):=\frac{2\pi^{d/2}}{\Gamma(d/2)}\abs{t-y}^2,
\]
for $\vxi^{\ast}|\psi\in\Input$, $y\in\Output$, and $t\in\RR$.
Thus, $\left\{\loss_n:n\in\NN\right\}$ satisfies Condition (IV).
Since $f\in\Cont(\Omega)$ and $f|_{\partial\Omega}\in\Cont(\partial\Omega)$ for all $f\in\Banach$, the discrete integral approximation ensures that $R_n(f):=\loss_n\left(\vxi_{n}^{\ast}|\vpsi_{n},\vy_n,\langle\!\langle f,\vxi_{n}^{\ast}|\vpsi_n \rangle\!\rangle\right)$ satisfies Condition (I).

Therefore, Theorems~\ref{Thm:ConvThm}, \ref{Thm:ConvThm-subnet}, \ref{Thm:ConvThm-lambda}, and \ref{Thm:App} hold true.
This ensures that there exists a $f_{nm}^{\lambda}$ solved from Optimization \eqref{eq:RERM-App} to approximate $u$. 
Moreover, the local error bounds of $f_{nm}^{\lambda}$ can be derived from the testing data, as established in Theorem~\ref{Thm:Error}.  
\end{example}

\begin{remark}
If the input training data $\vxi_{n}^{\ast}|\vpsi_{n}$ are fixed, 
then $\vomega_m$ uniquely solved from Optimization~\eqref{eq:RERM-App-par} is only dependent on the output training data $\vy_n$ such that $f_{nm}^{\lambda}=\Gamma_m\left(\vomega_m\right)$.
Thus, there exits a map $\Xi_{nm}^{\lambda}$ from $\Output^n$ into $\Omega_m$ such that $\vomega_m=\Xi_{nm}^{\lambda}\left(\vy_n\right)$.
Let $\vzeta_n^{\ast}:=\left(\delta_{x_{n1}},\delta_{x_{n2}},\cdots,\delta_{x_{nn}},
\delta_{\rho_{n1}},\delta_{\rho_{n2}},\cdots,\delta_{\rho_{nn}}\right)$.
Thus, $\vy_n=\langle (g,h),\vzeta_n^{\ast}\rangle$.
In conclusion, we have a composition operator $\Gamma_m\circ\Xi_{nm}^{\lambda}\circ\vzeta_n^{\ast}$
from $\Cont(\Omega)\times\Cont(\partial\Omega)$ into $\Nueral_{m}$ such that 
$f_{nm}^{\lambda}=\Gamma_m\circ\Xi_{nm}^{\lambda}\circ\vzeta_n^{\ast}(g,h)$.
Clearly, $\Xi_{nm}^{\lambda}$ is strongly correlated to the steady-state Allen–Cahn equation.
\end{remark}

\begin{example}\label{Exa:LE}
Let $\Omega:=[0,1]^d$.
We study a Lane–Emden equation with Dirichlet boundary, that is,
\[
\left\{
\begin{aligned}
\Delta u+u^q&=0,&\text{in }\Omega,\\
u&\geq0,&\text{in }\Omega,\\
u&=h,&\text{on }\partial\Omega,
\end{aligned}
\right.
\]
where $q\geq1$ and $h\in\Cont(\partial\Omega)$ is a nonnegative function.
Suppose that the Lane-Emden equation exists a strong solution $u\in\Banach$.

Clearly, $u\geq0$ implies that $\max\{0,-u\}=0$. Let an expected risk function
\[
R(f):=\int_{\Omega}\abs{\Delta f(x)+f(x)^q}^2\ud x+\int_{\Omega}\max\left\{0,-f(x)\right\}\ud x+\int_{\partial\Omega}\abs{f(\rho)-h(\rho)}^2\ud S,
\]
for $f\in\Banach$.
Thus, $R(u)=0$. It implies that $u$ is a minimizer of Optimization~\eqref{eq:TRM}, that is, $u\in\Sset^{0}\left(\Banach\right)$.

Let $x_{n1},x_{n2},\ldots,x_{nn}\in[0,1]^d$ be Halton points and $\rho_{n1},\rho_{n2},\ldots,\rho_{nn}\in\partial\Omega$ be uniform grid points. Thus, we have
\[
\int_{\Omega}G(x)\ud x=\lim_{n\to\infty}\frac{1}{n}\sum_{k=1}^{n}G(x_{nk}),\quad
\int_{\partial\Omega}H(\rho)\ud S=\lim_{n\to\infty}\frac{2d}{n}\sum_{k=1}^{n}H(\rho_{nk}).
\]
where $G\in\Cont(\Omega)$ and $H\in\Cont(\partial\Omega)$. 
Let
\[
\psi_{nk}\left(s_1,s_2\right):=s_1+s_2^q,\quad
\psi_{n(n+j)}(s):=s,\quad\text{for }s_1,s_2,s\in\RR\text{ and }k\in\NN_n,~j\in\NN_{2n}.
\]
Now we look at training data from the Lane–Emden equation, that is,
\[
\left(\vxi_{n1}^{\ast}|\psi_{n1},y_{n1}\right),\left(\vxi_{n2}^{\ast}|\psi_{n2},y_{n2}\right),
\ldots,\left(\vxi_{nN_n}^{\ast}|\psi_{nN_n},y_{nN_n}\right),
\]
where $N_n:=3n$,
\[
\vxi_{nk}^{\ast}:=\left(\delta_{x_{nk}}\circ\Delta,\delta_{x_{nk}}\right),\quad
\vxi_{n(n+k)}^{\ast}:=\delta_{x_{nk}},\quad
\vxi_{n(2n+k)}^{\ast}:=\delta_{\rho_{nk}},
\]
and
\[
y_{nk}:=0,\quad y_{n(n+k)}:=1,\quad y_{n(2n+k)}:=h\left(\rho_{nk}\right),
\]
for $k\in\NN_n$.
A direct check confirms that $\Funset_{\Data}$ and $\Psi_{\Data}$ satisfy Condition (I) and (III), respectively.

Next, we construct a multi-loss function
\[
\begin{aligned}
\loss_n\left(\vxi_{n}^{\ast}|\vpsi_{n},\vy_n,\vt\right):=&
\frac{1}{n}\sum_{k=1}^nL_1\left(\vxi_{nk}^{\ast}|\psi_{nk},y_{nk},t_{k}\right)
+\frac{1}{n}\sum_{k=1}^nL_2\big(\vxi_{n(n+k)}^{\ast}|\psi_{n(n+k)},y_{n(n+k)},t_{n+k}\big)\\
&+\frac{1}{n}\sum_{k=1}^nL_3\big(\vxi_{n(2n+k)}^{\ast}|\psi_{n(2n+k)},y_{n(2n+k)},t_{2n+k}\big),
\end{aligned}
\]
for $\vt\in\RR^{N_n}$, where
\[
L_1\left(\vxi^{\ast}|\psi,y,t\right):=\abs{t-y}^2,~
L_2\left(\vxi^{\ast}|\psi,y,t\right):=\max\left\{0,-yt\right\},~
L_3\left(\vxi^{\ast}|\psi,y,t\right):=2d\abs{t-y}^2,
\]
for $\vxi^{\ast}|\psi\in\Input$, $y\in\Output$, and $t\in\RR$.
Thus, $\left\{\loss_n:n\in\NN\right\}$ satisfies Condition (IV).
Since $f\in\Cont(\Omega)$ and $f|_{\partial\Omega}\in\Cont(\partial\Omega)$ for all $f\in\Banach$, the discrete integral approximation ensures that $R_n(f):=\loss_n\left(\vxi_{n}^{\ast}|\vpsi_{n},\vy_n,\langle\!\langle f,\vxi_{n}^{\ast}|\vpsi_n \rangle\!\rangle\right)$ satisfies Condition (I).
\end{example}

\begin{example}\label{Exa:MA}
Let $\Omega:=[0,1]^d$. Thus, $\Omega$ is convex.
We study a Monge–Ampère equation with Dirichlet boundary, that is,
\[
\left\{
\begin{aligned}
\det D^2u&=g,&\text{in }\Omega,\\
u&=0,&\text{on }\partial\Omega,\\
u&\text{ is convex},
\end{aligned}
\right.
\]
where $D^2$ is a Hessian differential matrix, $\det$ is a determinant of a matrix, and $g\in\Cont(\Omega)$ is a nonnegative function.
Suppose that the Monge–Ampère equation exists a strong solution $u\in\Banach$.

Since $u$ is convex and $\Omega$ is convex, $D^2u(x)$ is a symmetric positive definite matrix for all $x\in\Omega$.
This shows that $\vv\cdot D^2u(x)\vv\geq0$ for all $\vv\in\RR^d$.
Thus, $\inf_{\norm{\vv}_2\leq1}\vv\cdot D^2u(x)\vv\geq0$.
Let an expected risk function
\[
R(f):=\int_{\Omega}\abs{\det D^2f(x)-g(x)}^2\ud x+\int_{\partial\Omega}\abs{f(\rho)}^2\ud S+\int_{\Omega}\max\left\{0,-\inf_{\norm{\vv}_2\leq1}\vv\cdot D^2f(x)\vv\right\}\ud x,
\]
for $f\in\Banach$. Thus, $R(u)=0$. It implies that $u$ is a minimizer of Optimization~\eqref{eq:TRM}, that is, $u\in\Sset^{0}\left(\Banach\right)$.

Let $x_{n1},x_{n2},\ldots,x_{nn}\in[0,1]^d$ be Halton points and $\rho_{n1},\rho_{n2},\ldots,\rho_{nn}\in\partial\Omega$ be uniform grid points. Thus, we have
\[
\vxi_{nk}^{\ast}:=\delta_{x_{nk}}\circ D^2,\quad
\vxi_{n(n+k)}^{\ast}:=\delta_{\rho_{nk}},\quad
\vxi_{n(2n+k)}^{\ast}:=\delta_{x_{nk}}\circ D^2,
\]
for $k\in\NN_n$.
Here, $\vxi_{nk}^{\ast}$ is rewritten as a matrix in $\Banach_{\ast}^{d\times d}$ for computation.
Let $\left\{\vv_j:j\in\NN\right\}$ be dense in $\left\{\vv\in\RR^d:\norm{\vv}_2\leq1\right\}$.
Thus,
\[
\inf_{\norm{\vv}_2\leq1}\vv\cdot\vs\vv=\lim_{n\to\infty}\min_{j\in\NN_n}\vv_j\cdot\vs\vv_j,
\quad\text{for any }\vs\in\RR^{d\times d}.
\]
For the input data from the Monge–Ampère equation, we choose
\[
\psi_{nk}(\vs):=\det\left(\vs\right),~
\psi_{n(n+k)}(s):=s,~
\psi_{n(2n+k)}(\vs):=\min_{j\in\NN_n}\vv_j\cdot\vs\vv_j,
~\text{for }\vs\in\RR^{d\times d},~s\in\RR\text{ and }k\in\NN_n.
\]
Therefore, we have the training data
\[
\left(\vxi_{n1}^{\ast}|\psi_{n1},y_{n1}\right),\left(\vxi_{n2}^{\ast}|\psi_{n2},y_{n2}\right),
\ldots,\left(\vxi_{nN_n}^{\ast}|\psi_{nN_n},y_{nN_n}\right),
\]
where $N_n=3n$ and 
\[
y_{nk}:=g\left(x_{nk}\right),\quad y_{n(n+k)}:=0,\quad y_{n(2n+k)}:=1,
\]
for $k\in\NN_{n}$. A direct check confirms that $\Funset_{\Data}$ and $\Psi_{\Data}$ satisfy Condition (I) and (III), respectively.

Next, we construct a multi-loss function
\[
\begin{aligned}
\loss_n\left(\vxi_{n}^{\ast}|\vpsi_{n},\vy_n,\vt\right):=&
\frac{1}{n}\sum_{k=1}^nL_1\left(\vxi_{nk}^{\ast}|\psi_{nk},y_{nk},t_{k}\right)
+\frac{1}{n}\sum_{k=1}^nL_2\big(\vxi_{n(n+k)}^{\ast}|\psi_{n(n+k)},y_{n(n+k)},t_{n+k}\big)\\
&+\frac{1}{n}\sum_{k=1}^nL_3\big(\vxi_{n(2n+k)}^{\ast}|\psi_{n(2n+k)},y_{n(2n+k)},t_{2n+k}\big),
\end{aligned}
\]
for $\vt\in\RR^{N_n}$, where
\[
L_1\left(\vxi^{\ast}|\psi,y,t\right):=\abs{t-y}^2,\quad
L_2\left(\vxi^{\ast}|\psi,y,t\right):=2d\abs{t-y}^2,\quad
L_3\left(\vxi^{\ast}|\psi,y,t\right):=\max\left\{0,-yt\right\},
\]
for $\vxi^{\ast}|\psi\in\Input$, $y\in\Output$, and $t\in\RR$.
Thus, $\left\{\loss_n:n\in\NN\right\}$ satisfies Condition (IV).
Since $f\in\Cont(\Omega)$ and $f|_{\partial\Omega}\in\Cont(\partial\Omega)$ for all $f\in\Banach$, the discrete integral approximation ensures that $R_n(f):=\loss_n\left(\vxi_{n}^{\ast}|\vpsi_{n},\vy_n,\langle\!\langle f,\vxi_{n}^{\ast}|\vpsi_n \rangle\!\rangle\right)$ satisfies Condition (I).

Therefore, Theorems~\ref{Thm:App},~\ref{Thm:ConvThm}, \ref{Thm:ConvThm-subnet}, and \ref{Thm:ConvThm-lambda} hold true.
This ensures that there exists a $f_{nm}^{\lambda}$ solved from Optimization \eqref{eq:RERM-App} to approximate $u$. 
Moreover, the local error bounds of $f_{nm}^{\lambda}$ can be derived from the testing data, as established in Theorem~\ref{Thm:Error}.  
\end{example}

\begin{remark}
To simplify the discussion, in this section we restrict our attention to strong solutions of the partial differential equations.
In fact, the Hölder spaces can be replaced with appropriate Sobolev spaces to analyze weak solutions as well.
While we focus here exclusively on employing fully connected neural networks to construct the learned functions,
$\Nueral_{m}$ can also be built using other classes of approximating functions, such as DeepONets in \cite{LanthalerMishra2022}.
In this section, we restrict our attention to noise-free data.
More generally, the learning solutions can be constructed for ill-posed partial differential equations, with the regularization parameters chosen according to the noise level.
Given the training data, the testing data can then be utilized to learn $\lambda$.
Leveraging this learning framework, we will construct a numerical solver adaptable to a wide range of partial differential equations using both simulated and experimental data.
\end{remark}

\section{Proofs of Theorems}\label{sec:Proof}

Now we prove all lemmas and theorems in this article.
The key technique in the proofs lies in transferring the underlying structures to the setting of linear-functional data in \cite{Ye2025}. 

Let
\[
\vv_n\left(\vz_n\right):=\big(z_{n1},z_{n(p_{n1}+1)},\cdots,z_{n(M_n-p_{nN_n}+1)}\big)\in\Output^{N_n},
\quad\text{for }\vz_n\in\Output^{M_n}.
\]
Therefore, we utilize $\vpsi_n$ to construct a multi-loss function for linear-functional data such as in \cite{Ye2025}, that is,
\[
\loss_n^{\vpsi_n}:\Banach_{\ast}^{M_n}\times\Output^{M_n}\times\RR^{M_n}
\to[0,\infty),
\]
such that
\[
\loss_n^{\vpsi_n}\left(\vxi_{n}^{\ast},\vz_n,\vs\right):=
\loss_n\left(\vxi_{n}^{\ast}|\vpsi_n,\vv_n\left(\vz_n\right),\vpsi_n(\vs)\right),
\]
for all $\vxi_{n}^{\ast}\in\Banach_{\ast}^{M_n}$, $\vz_{n}\in\Output^{M_n}$, and $\vs\in\RR^{M_n}$.

\begin{lemma}\label{Lm:Loss-Cont}
If $\loss_n$ is a lower semi-continuous or continuous multi-loss function, then 
$\loss_n^{\vpsi_n}$ is a lower semi-continuous or continuous multi-loss function such as in \cite{Ye2025}.
\end{lemma}
\begin{proof}
The proof is straightforward and hence complete.
\end{proof}

\begin{lemma}\label{Lm:Loss-Convex}
Suppose that all elements of $\vpsi_n$ are convex functions.
If $\loss_n$ is a convex multi-loss function,
then $\loss_n^{\vpsi_n}$ is a convex function such as in \cite{Ye2025}.
\end{lemma}
\begin{proof}
The proof is straightforward and hence complete.
\end{proof}

\begin{lemma}\label{Lm:Loss-ULLC}
Suppose that $\Psi_{\Data}$ is uniformly local Lipschitz continuous and $\Psi_{\Data}$ is uniformly bounded at the origin.
If $\left\{\loss_n:n\in\NN\right\}$ is uniformly local Lipschitz continuous, then 
$\left\{\loss_n^{\vpsi_n}:n\in\NN\right\}$ is uniformly local Lipschitz continuous such as in \cite{Ye2025}.
\end{lemma}
\begin{proof}
We choose any $\theta>0$. Since $\Psi_{\Data}$ is uniformly local Lipschitz continuous,
there exists a $B_{\theta}>0$ such that
\[
\abs{\psi_{nk_n}\left(\vs_1\right)-\psi_{nk_n}\left(\vs_2\right)}
\leq B_{\theta}\norm{\vs_1-\vs_2}_{\infty},
\quad\text{for all }\vs_1,\vs_2\in[-\theta,\theta]^{p_{nk_n}},
\]
for any $k_n\in\NN_{N_n}$ and $n\in\NN$. Thus, 
\begin{equation}\label{eq:MultiLoss-1}
\norm{\vpsi_{n}\left(\vs_1\right)-\vpsi_{n}\left(\vs_2\right)}_{\infty}
\leq B_{\theta}\norm{\vs_1-\vs_2}_{\infty},
\quad\text{for all }\vs_1,\vs_2\in[-\theta,\theta]^{M_n},
\end{equation}
for any $n\in\NN$.
Since $\Psi_{\Data}$ is uniformly bounded at the origin, there exists a $B_{\theta}>0$ such that
\begin{equation}\label{eq:MultiLoss-2}
\norm{\vpsi_n(0)}_{\infty}\leq B_{0},
\end{equation}
for any $n\in\NN$. Combining Equations \eqref{eq:MultiLoss-1} and \eqref{eq:MultiLoss-2}, we have
\[
\norm{\vpsi_n(\vs)}_{\infty}\leq\norm{\vpsi_n(\vs)-\vpsi_n(0)}_{\infty}+\norm{\vpsi_n(0)}_{\infty}
\leq B_{\theta}\theta+B_{0},
\]
for any $\vs\in[-\theta,\theta]^{M_n}$. 
Let $\vartheta:=B_{\theta}\theta+B_{0}$
Since $\left\{\loss_n:n\in\NN\right\}$ is uniformly local Lipschitz continuous,
there exists a $C_{\vartheta}>0$ such that
\[
\begin{split}
&\abs{\loss_n^{\vpsi_n}\left(\vxi_{n}^{\ast},\vz_n,\vs_1\right)-\loss_n^{\vpsi_n}\left(\vxi_{n}^{\ast},\vz_n,\vs_2\right)}\\
=&\abs{\loss_n\left(\vxi_{n}^{\ast}|\vpsi_n,\vv_n\left(\vz_n\right),\vpsi_n\left(\vs_1\right)\right)
-\loss_n\left(\vxi_{n}^{\ast}|\vpsi_n,\vv_n\left(\vz_n\right),\vpsi_n\left(\vs_2\right)\right)}\\
\leq&C_{\vartheta}\norm{\vpsi_n\left(\vs_1\right)-\vpsi_n\left(\vs_2\right)}
\leq C_{\vartheta}B_{\theta}\norm{\vs_1-\vs_2}_{\infty},
\end{split}
\]
for all $\vs_1,\vs_2\in[-\theta,\theta]^{M_n}$,
where $C_{\vartheta}$ is independent of any $\vxi_{n}^{\ast}\in\Banach_{\ast}^{M_n}$, 
$\vz_n\in\Output^{M_n}$, and $n\in\NN$.
Therefore, we conclude that
\[
\sup_{\vxi_{n}^{\ast}\in\Banach_{\ast}^{M_n},\vz_n\in\Output^{M_n}}
\abs{\loss_n^{\vpsi_n}\left(\vxi_{n}^{\ast},\vz_n,\vs_1\right)-\loss_n^{\vpsi_n}\left(\vxi_{n}^{\ast},\vz_n,\vs_2\right)}
\leq C_{\vartheta}B_{\theta}\norm{\vs_1-\vs_2}_{\infty},
\]
for all $\vs_1,\vs_2\in[-\theta,\theta]^{M_n}$, where $C_{\vartheta}B_{\theta}$ is independent of any $n\in\NN$.
\end{proof}

Let
\[
\vu_n\left(\vy_n\right):=\left(\vz_{n1},\vz_{n1},\cdots,\vz_{nN_n}\right)\in\Output^{M_n},
\quad\text{for }\vy_n\in\Output^{N_n},
\]
where
\[
\vz_{nk}:=\left(y_{nk},0,\cdots,0\right)\in\Output^{p_{nk}},\quad\text{for any }k\in\NN_{N_n}.
\]
\begin{lemma}\label{Lm:Loss-Tran}
Then
\[
R_n(f)=\loss_n^{\vpsi_n}\left(\vxi_{n}^{\ast},\vu_n\left(\vy_n\right),\langle f,\vxi_{n}^{\ast}\rangle\right),
\quad\text{for all }f\in\Banach.
\]
\end{lemma}
\begin{proof}
Since $\vv_n\left(\vu_n\left(\vy_n\right)\right)=\vy_n$, the proof follows immediately from the construction of $\loss_n^{\vpsi_n}$.
\end{proof}

\begin{proof}[{\bf Proof of Theorems \ref{Thm:ConvThm}, \ref{Thm:ConvThm-subnet}, and \ref{Thm:ConvThm-lambda}}]
Lemma~\ref{Lm:Loss-Tran} ensures that Optimization~\ref{eq:RERM} can be equivalently reformulated as the regularized learning problem for linear-functional data in \cite{Ye2025} with the multi-loss function $\loss_n^{\vpsi_n}$.
Moreover, Lemma~\ref{Lm:Loss-ULLC} ensures that $\left\{\loss_n^{\vpsi_n}:n\in\NN\right\}$ is uniformly local Lipschitz continuous. This shows that Conditions (I-II) stated in \cite{Ye2025} hold true.
Therefore, it follows from \cite[Theorems~3,~4, and~5]{Ye2025} that the conclusions hold, respectively.
\end{proof}

\begin{remark}
In this article, we focus on the neural networks but not support vector machines, and thus we do not redo the representer theorem. In the same manner, Lemma~\ref{Lm:Loss-Tran} ensures that Optimization~\ref{eq:RERM} can be equivalently reformulated as the regularized learning problem for linear-functional data in \cite{Ye2025} with the multi-loss function $\loss_n^{\vpsi_n}$.
Since Lemma~\ref{Lm:Loss-Cont} ensures that $\loss_n^{\vpsi_n}$ is a lower semi-continuous multi-loss function,
\cite[Theorem~1]{Ye2025} ensures that there exists a $\vc_n\in\RR^{M_n}$ such that
$\vc_n\cdot\vxi_n^{\ast}\in\partial\norm{\cdot}\big(f_{n}^{\lambda}\big)$ and
$\vc_n\cdot\langle f_{n}^{\lambda},\vxi_n^{\ast}\rangle=\norm{f_{n}^{\lambda}}$.
\end{remark}

Since we relax the original condition of universal approximation, 
we reprove the pseudo-approximation theorem by the same techniques in \cite[Theorem~2]{Ye2025}.

\begin{proof}[{\bf Proof of Theorem \ref{Thm:App}}]
Lemma~\ref{Lm:Loss-Cont} ensures that $\loss_n^{\vpsi_n}$ is a continuous multi-loss function.
Thus, \cite[Lemma~4]{Ye2025} ensures that $\Sset_{n}^{\lambda}\left(\Banach\right)$ is nonempty.
We take a $g_0\in\Sset_{n}^{\lambda}\left(\Banach\right)$.
The universal approximation guarantees that there exists a sequence $\left(g_{m}\right)$ such that
$g_m\in\Nueral_{m}$ for all $m\in\NN$,
\begin{equation}\label{eq:ThmApp-1}
\lim_{m\to\infty}\langle g_m,\xi^{\ast}\rangle=\langle g_0,\xi^{\ast}\rangle,
\quad\text{for all }\xi^{\ast}\in\Banach_{\ast},
\end{equation}
and
\begin{equation}\label{eq:ThmApp-2}
\lim_{m\to\infty}\norm{g_m}=\norm{g_0}.
\end{equation}
Lemma~\ref{Lm:Loss-Tran} ensures that $R_n$ can be equivalently reformulated for linear-functional data in \cite{Ye2025} with the multi-loss function $\loss_n^{\vpsi_n}$.
Since $\loss_n^{\vpsi_n}$ is a continuous multi-loss function, $\risk_n$ is weakly* continuous.
Thus, Equations \eqref{eq:ThmApp-1} and \eqref{eq:ThmApp-2} shows that
\begin{equation}\label{eq:ThmApp-3}
\risk_n\left(g_0\right)+\lambda\regfun\left(\norm{g_0}\right)
=
\lim_{m\to\infty}\risk_n\left(g_{m}\right)+\lambda\regfun\left(\norm{g_{m}}\right).
\end{equation}

Next, \cite[Lemma~5]{Ye2025} ensures that $\Sset_{n}^{\lambda}\left(\Nueral_m\right)$ is nonempty for all $m\in\NN$.
Thus, $\big(f_{nm}^{\lambda}\big)$ is well-defined.
\cite[Lemma~9]{Ye2025} ensures that there exits a $r>0$ such that $\big(f_{nm}^{\lambda}\big)\subseteq r\Ball_{\Banach}$,
where $\Ball_{\Banach}$ is a closed unit ball of $\Banach$.
Therefore, the Banach-Alaoglu theorem ensures that there exists a weakly* convergent subnet $\big(f_{nm_{\alpha}}^{\lambda}\big)$
of $\big(f_{nm}^{\lambda}\big)$ to an element $f_0\in r\Ball_{\Banach}$.
Clearly, $\lim_{\alpha}m_{\alpha}=\infty$.
Moreover, we also have
\[
\risk_n\left(f_0\right)+\lambda\regfun\left(\norm{f_0}\right)
\leq
\liminf_{\alpha}\risk_n\big(f_{nm_{\alpha}}^{\lambda}\big)+\lambda\regfun\big(\norm{f_{nm_{\alpha}}^{\lambda}}\big).
\]
We will now prove that $f_0\in\Sset_{n}^{\lambda}\left(\Banach\right)$.
Since $g_{m_{\alpha}}\in\Nueral_{m_{\alpha}}$, we have
\[
\liminf_{\alpha}\risk_n\big(f_{nm_{\alpha}}^{\lambda}\big)+\lambda\regfun\big(\norm{f_{nm_{\alpha}}^{\lambda}}\big)
\leq\liminf_{\alpha}\risk_n\left(g_{m_{\alpha}}\right)+\lambda\regfun\left(\norm{g_{m_{\alpha}}}\right).
\]
Thus,
\begin{equation}\label{eq:ThmApp-5-1}
\risk_n\left(f_0\right)+\lambda\regfun\left(\norm{f_0}\right)
\leq
\liminf_{\alpha}\risk_n\left(g_{m_{\alpha}}\right)+\lambda\regfun\left(\norm{g_{m_{\alpha}}}\right).
\end{equation}
We conclude from Equations \eqref{eq:ThmApp-3} and \eqref{eq:ThmApp-5-1} that
\[
\risk_n\left(f_0\right)+\lambda\regfun\left(\norm{f_0}\right)
\leq
\risk_n\left(g_0\right)+\lambda\regfun\left(\norm{g_0}\right)
=\inf_{f\in\Banach}\risk_n\left(f\right)+\lambda\regfun\left(\norm{f}\right),
\]
hence that $f_0$ is a minimizer of Optimization \eqref{eq:RERM}.

Since
\[
\risk_n\left(g_0\right)=\lim_{\alpha}\risk_n\left(g_{m_{\alpha}}\right),
\quad
\regfun\left(\norm{g_0}\right)=\lim_{\alpha}\regfun\left(\norm{g_{m_{\alpha}}}\right),
\]
and
\begin{equation}\label{eq:ThmApp-9}
\risk_n\left(f_0\right)=\lim_{\alpha}\risk_n\big(f_{nm_{\alpha}}^{\lambda}\big),
\end{equation}
we have
\[
\lim_{\alpha}\risk_n\left(g_{m_{\alpha}}\right)-\risk_n\big(f_{nm_{\alpha}}^{\lambda}\big)
+\lambda\regfun\left(\norm{g_{m_{\alpha}}}\right)
=
\risk_n\left(g_0\right)-\risk_n\left(f_0\right)+\lambda\regfun\left(\norm{g_0}\right).
\]
Moreover, since $f_0,g_0\in\Sset_{n}^{\lambda}\left(\Banach\right)$, we have
\[
\risk_n\left(g_0\right)-\risk_n\left(f_0\right)+\lambda\regfun\left(\norm{g_0}\right)
=\lambda\regfun\left(\norm{f_0}\right).
\]
Thus,
\[
\lim_{\alpha}\risk_n\left(g_{m_{\alpha}}\right)-\risk_n\big(f_{nm_{\alpha}}^{\lambda}\big)
+\lambda\regfun\left(\norm{g_{m_{\alpha}}}\right)
=
\lambda\regfun\left(\norm{f_0}\right).
\]
Since $f_{nm_{\alpha}}\in\Sset_{n}^{\lambda}\left(\Nueral_{m_{\alpha}}\right)$
and $g_{m_{\alpha}}\in\Nueral_{m_{\alpha}}$, we have
\[
\lambda\limsup_{\alpha}\regfun\big(\norm{f_{nm_{\alpha}}^{\lambda}}\big)\leq
\limsup_{\alpha}\risk_n\left(g_{m_{\alpha}}\right)-\risk_n\big(f_{nm_{\alpha}}^{\lambda}\big)
+\lambda\regfun\left(\norm{g_{m_{\alpha}}}\right).
\]
Thus,
\[
\lambda\limsup_{\alpha}\regfun\big(\norm{f_{nm_{k_{\alpha}}}^{\lambda}}\big)\leq\lambda\regfun\left(\norm{f_0}\right).
\]
Since $\norm{\cdot}$ is weakly* lower semi-continuous, we have
\[
\regfun\left(\norm{f_0}\right)\leq
\liminf_{\alpha}\regfun\big(\norm{f_{nm_{\alpha}}^{\lambda}}\big).
\]
Therefore,
\begin{equation}\label{eq:ThmApp-12}
\regfun\left(\norm{f_0}\right)=\lim_{\alpha}\regfun\big(\norm{f_{nm_{\alpha}}^{\lambda}}\big).
\end{equation}
Combining Equations \eqref{eq:ThmApp-9} and \eqref{eq:ThmApp-12}, we have
\[
\risk_n\left(f_0\right)+\lambda\regfun\left(\norm{f_0}\right)
=\lim_{\alpha}\risk_n\big(f_{nm_{\alpha}}^{\lambda}\big)+\lambda\regfun\big(\norm{f_{nm_{\alpha}}^{\lambda}}\big).
\]
\cite[Lemma~6]{Ye2025} ensures that
\[
\norm{f_0}=\lim_{\alpha}\norm{f_{nm_{\alpha}}^{\lambda}}.
\]
\end{proof}

\begin{proof}[{\bf Proof of Theorem \ref{Thm:Error}}]
Let $e_{\alpha}:=f^{0}-f_{n_{\alpha}m_{\alpha}}^{\lambda_{\alpha}}$.
Thus, 
$\norm{e_{\alpha}}\leq2\norm{f^0}+1$
and
$z_k-\langle f_{n_{\alpha}m_{\alpha}}^{\lambda_{\alpha}},\zeta_k^{\ast}\rangle=\epsilon_k-\langle e_{\alpha},\zeta_k^{\ast}\rangle$ for all $k\in\NN_M$.
For any $\xi^{\ast}\in\Funset$, we have
\[
\abs{\langle e_{\alpha},\xi^{\ast}\rangle}\leq
\abs{\langle e_{\alpha},\xi^{\ast}-\zeta_k^{\ast}\rangle}+\abs{\langle e_{\alpha},\zeta_k^{\ast}\rangle}
\leq\norm{e_{\alpha}}\norm{\xi^{\ast}-\zeta_k^{\ast}}_{\ast}+\abs{z_k-\langle f_{n_{\alpha}m_{\alpha}}^{\lambda_{\alpha}},\zeta_k^{\ast}\rangle}+\abs{\epsilon_k},
\]
for any $k\in\NN_M$. Therefore, we conclude that
\[
\sup_{\xi^{\ast}\in\Funset}\leq C_0h_{\Test}+q_{\Test}+\tau_{\Test}.
\]
\end{proof}

\begin{lemma}\label{Lm:Compact}
Suppose that $\Omega$ is a compact set of $\RR^d$
and $\delta_{x}\circ\partial^{\beta}\in\Banach_{\ast}$ for all $x\in\Omega$,
where $\beta\in\NN_0^d$ and $\NN_0:=\NN\cup\{0\}$.
If $\Banach$ is embedded into $\Cont^{\ell,\vartheta}(\Omega)$, then
$\left\{\delta_{x_n}\circ\partial^{\beta}:n\in\NN\right\}$ is relatively compact in $\Banach_{\ast}$ for any $\left\{x_n:n\in\NN\right\}\subseteq\Omega$, where the exponent $\vartheta>0$ and the order $\ell\in\NN_0$ such that $\abs{\beta}\leq\ell$.  
\end{lemma}
\begin{proof}
Following the same argument as in \cite[Lemma~2]{Ye2025} with $\delta_x$ replaced by $\delta_{x}\circ\partial^{\beta}$, the desired result follows similarly.
\end{proof}

\section{Final Remark}\label{sec:Final}

In this article, we extend the theory of regularized learning from linear-functional data to nonlinear-functional data.
The extended results of regularized learning further refines the meta theory of machine learning in \cite{Ye2025}.
This extended framework ensures that learning solutions to nonlinear partial differential equations can be reliably reconstructed from nonlinear-functional data.
Generally speaking, nonlinear-functional data are different from traditional vector-valued data in that they encode information of underlying physical models within discrete observations.
While we focus here exclusively on stationary nonlinear partial differential equations,
the same methods of regularized learning can be naturally integrated with classical numerical schemes to solve evolutionary 
partial differential equations.
Under alternative topologies, one could potentially adopt the current three-step learning framework—proceeding from the original problem to discrete data representation and ultimately to algorithmic construction—to investigate more general convergence conditions and accommodate diverse practical applications.
Roughly speaking, locally interpretable approximations are globally connected by the learning solutions at distinct subdomains arising in multimodal and multiscale problems.
Our guiding philosophy is to employ regularized learning methods to approximate unknown governing rules by integrating observational data and physical models, similar as the Tai Chi diagram.
Since regularization serves as the natural remedy for ill-posed problems,
regularized learning coupled with weak* topology provides an indispensable analytical foundation for
emerging operator learning targeting discontinuous operators.
In our next work, we will develop a novel algorithm of operator learning for partial differential equations based on the framework of regularized learning such as neural operators in \cite{KovachkiLiLiuEtc2023,LanthalerMishra2022}.

\section*{Acknowledgments}
The author is supported by
the National Natural Science Foundation of China \#12571102,
the Guangdong Basic and Applied Basic Research Foundation \#2024A1515012288,
and the National Key Research and Development of China \#2025YFE0213502.
The author is grateful to the Gemini 3.8 for the valuable assistance with English grammar and manuscript polishing.


\end{document}